\documentclass[10pt,a4paper]{article}
\usepackage{indentfirst}
\usepackage{authblk}
\usepackage{amsmath,amssymb,amsfonts,amsthm,graphics,amssymb,amsmath,graphicx,graphics,amsthm,amsfonts,mathrsfs,multicol,multirow, amscd,color}
\usepackage{amsmath,amssymb,amsthm}
\usepackage{xcolor,tikz}
\usepackage{hyperref}

\IfFileExists{ulem.sty}{\usepackage[normalem]{ulem}}{}

\usepackage{amsmath,amsthm}
 \usepackage{amssymb}
 \usepackage{amsfonts}
 \usepackage{mathrsfs}
 \usepackage{amssymb,amsmath,graphicx,graphics,amsthm,amsfonts,mathrsfs,multicol,multirow, amscd,color,amssymb,caption}
 \usepackage{graphicx}
\usepackage{makeidx}
\usepackage{color}
\newtheoremstyle{mystyle}
{}
{}
{}
{} 
{\bfseries}
{} 
{.5em}
{}

\theoremstyle{plain}
\newtheorem{theorem}{\bf Theorem}[section]
\newtheorem{proposition}[theorem]{\bf Proposition}

\newtheorem{lemma}[theorem]{\bf Lemma}
\newtheorem{corollary}[theorem]{\bf Corollary}

\newcounter{countcase}

\newcounter{countclaim}
\def\inclaim{\addtocounter{countclaim}{1}
	{\vspace{0.2 cm}\noindent {\bf Claim \thecountclaim}: }}

\def\endproof{\hfill \ \ \hbox{$\sqcup$}\llap{\hbox{$\sqcap$}}}

\newcommand{\R}{\mathcal{R}}

\newcommand{\Q}{\mathcal{Q}}

\def\proof{\noindent {\bf Proof.}\ }
\def\endproof{\hfill \ \ \hbox{$\sqcup$}\llap{\hbox{$\sqcap$}}}

\newif\ifshowedits
\showeditstrue
\definecolor{LanguageEdit}{HTML}{00664F}
\definecolor{NotationEdit}{HTML}{762692}
\definecolor{CitationEdit}{HTML}{A24709}
\DeclareRobustCommand{\engedit}[1]{\ifshowedits\textcolor{LanguageEdit}{#1}\else#1\fi}

\newcommand {\rebibitem}[1] {\bibitem{#1} \red{[*: #1]}}

\renewcommand {\rebibitem}[1]
{\bibitem{#1}}

\begin{document}

\title{On minimal elementary graphs}

\author[1]{\small Xiao Zhao\thanks{Emails: zhaoxiao05@126.com}}

\author[2]{\small Fuliang Lu\thanks{Corresponding author. Emails: flianglu@163.com}}

\affil[1]{\footnotesize
College of Mathematics and Information Science,
Henan Normal University, Xinxiang, China
}

\affil[2]{\footnotesize School of Mathematics and Statistics, Minnan Normal University, Zhangzhou, China}

\maketitle

\begin{abstract}An edge is allowed if it belongs to a perfect matching.
A graph is elementary if its allowed edges form a connected spanning subgraph. An elementary graph is minimal if deleting any edge destroys this property.
Lov\'asz and Plummer [J. Combin. Theory, Ser. B 23 (1977) 127--138] showed that every minimal matching covered bipartite graph $G$ of order $n\geq 6$ has at most $(3|V(G)|-6)/2$ edges and at least $[(|V(G)|+15)/6]$ $2$-lines, where a $k$-line is an edge whose ends both have degree $k$.
In their book \textit{Matching Theory} (p.~195), they asked how many edges a minimal elementary graph other than $K_2$ can have.

In this paper, we first characterize minimal elementary graphs in terms of
even subdivisions of the removable edges and removable doubletons of a matching covered graph.
Answering this question of Lov\'asz and Plummer, we prove that every minimal elementary graph $G$ of order $n\ge6$ has at most $(3n-6)/2$ edges. This bound is sharp for every even $n\ge6$. Finally, we show that every minimal elementary graph $G$ other than
$K_2$ has at least $\Delta(G)$ pairwise vertex-disjoint $2$-lines. Equality is attained for $n=4$ and for every even $n\ge8$.
\end{abstract}



\section{Introduction}
 All graphs are finite, undirected and loopless, and have at least two vertices unless
otherwise specified. We allow parallel edges, especially when contracting vertex sets. We use the notation and terminology of matching covered graphs
in~\cite{lp-book,Lucchesi2024}. Let $G$ be a graph with vertex set $V(G)$ and edge set $E(G)$. The degree of a vertex $v$ in a graph $G$, denoted by $d_G(v)$, is the number of edges of $G$ incident with $v$, and $\Delta(G)$
denotes the maximum degree.
A {\it matching} is a set of edges with no end vertices in common.
A matching $M$ of $G$ is
called a {\it perfect matching} if every vertex of $G$ is incident with an edge of $M$.
An edge is {\it allowed} if it belongs to
some perfect matching. A connected graph of order at least two is {\it matching
covered} if every edge is allowed. A graph is {\it elementary} if its allowed edges
form a connected spanning subgraph. Equivalently, it contains a matching covered
spanning subgraph. In a matching covered graph $G$,
an edge $e$ is {\it removable} if $G-e$ is matching covered. A pair of distinct
edges $\{e,f\}$ is a {\it removable doubleton} if neither edge is removable and
$G-\{e,f\}$ is matching covered. Note that the two edges of each removable doubleton are nonadjacent.

A matching covered subgraph $H$ of $G$ is {\it conformal}
if $G-V(H)$ has a perfect matching.
 A path whose number of edges is odd is called an {\it odd-length path}.
An {\it even subdivision} of a graph $G$ is a graph obtained from $G$
by replacing each edge $e$ in a subset $F\subseteq E(G)$
with an odd-length path $P_e$
joining the ends of $e$ and having none of its internal vertices in $V(G)$. By an {\it even subdivision of a removable doubleton} of a matching covered graph, we mean an even subdivision of one or both of its edges.
Thus, any graph is an even subdivision of itself.
It is easy to see that a graph $G$ different from $K_2$ is
matching covered if and only if every even subdivision of $G$ is matching covered.
The {\it bicontraction} of a vertex $v$ of degree two is the operation of contracting both edges incident with $v$.
 A bicontraction of a vertex $v$ of degree two is {\it restricted} if at least one of the
two neighbors of $v$ also has degree two.


For a subset $X$ of the vertex set $V(G)$ of
a graph $G$, we denote the set of edges of $G$ which have exactly one end in $X$ by $\partial(X)$
and refer to it as the {\it cut} of $X$. (For a vertex $v$ of $G$, we simplify the notation $\partial(\{v\})$
to $\partial(v)$.) Write $\overline X=V(G)\setminus X$. If $G$ is connected and $C:=\partial(X)=\partial(Y)$, then $Y=X$ or $Y=\overline X$,
and we refer to $X$ and $\overline X$ as the shores of $C$.
A cut is {\it trivial} if either shore has just one vertex and is
nontrivial otherwise.
Given any cut $C:=\partial(X)$ of a graph $G$, one can obtain a graph by shrinking $X$
to a single vertex $x$ (and deleting any resulting loops); we denote it by $G/(X\rightarrow x)$
and refer to the vertex $x$ as its contraction vertex. The two graphs $G/(X\rightarrow x)$ and
$G/(\overline X\rightarrow \bar x)$  are the two {\it $C$-contractions} of $G$, denoted simply by $G/X$
and $G/\overline{X}$, respectively. A cut $C:=\partial(X)$ of a matching covered graph $G$ is
{\it separating} if both the $C$-contractions of $G$ are also matching covered. All trivial cuts
are clearly separating cuts. A matching covered graph with no nontrivial tight cut is a {\it brace} if it is bipartite and a {\it brick} otherwise. A brick with no nontrivial separating cut is a {\it solid brick}.

An elementary graph is {\it minimal} if the
removal of any edge results in a graph that is no longer elementary. A matching covered graph $G$ is minimal if $G-e$ is not a matching
covered graph for any edge $e$ in $G$.  Lov\'{a}sz and Plummer~\cite{lp-book} show that a bipartite graph is elementary if and only if it is matching covered. Consequently, a bipartite graph is minimal elementary if and only if it is minimal matching covered. These two notions need not coincide for nonbipartite graphs. For example, $K_4$ is minimal matching covered but contains a spanning $4$-cycle and hence is not a minimal elementary graph.

An edge whose ends both have degree
$k$ is called a \emph{$k$-line}. Let $\nu_2(G)$ denote the maximum number of pairwise vertex-disjoint
2-lines in  $G$.
Lov\'asz and Plummer~\cite{bipartite,lp-book} proved that for every minimal elementary bipartite graph $G$ of order $n\ge6$,
$\nu_2(G)\geq |E(G)|-|V(G)|+2$. They also established the bound $\nu_2(G)\geq [(|V(G)| +15)/6]$, which is sharp for every even $n>6$. Mallik, Diwan and
Kothari~\cite{mallik} characterized the minimal elementary bipartite graphs having
$2(|E(G)|-|V(G)|+2)$ vertices of degree two.

For minimal matching covered graphs,
He, Lu and Zhang~\cite{he-size} determined the sharp upper bound
$5(n-2)/2$ on the size of a minimal nonbipartite matching covered graph of even
order $n\ge6$. He, Lu and Xue~\cite{he-wheel} proved
that every minimal matching covered graph different from $K_2$ has minimum degree
two or three. He, Lu and Zhang~\cite{2-edge} proved that every such graph has two
vertex-disjoint edges, each a $2$-line or a $3$-line.

In this paper, we first characterize  minimal elementary graphs in terms of
even subdivisions of the removable edges and removable doubletons of a matching covered graph. We also prove that every minimal elementary graph of order $n\ge6$ has at most $(3n-6)/2$ edges and that this bound is sharp. Finally, we prove that every minimal elementary graph $G$ other than
$K_2$ has at least $\Delta(G)$ pairwise vertex-disjoint $2$-lines, and this bound is sharp for $n=4$ and for every even $n\ge8$. The main results are stated as follows:

\begin{theorem}\label{thm:main-2}
Let $G$ be a graph of order at least four that is not an even cycle. Then $G$ is minimal elementary if and only if it can be obtained from some matching covered graph $H$ by performing even subdivisions on all removable edges and removable doubletons of $H$.
\end{theorem}

\begin{theorem}\label{thm:main}
Let $G$ be a minimal elementary graph of order $n\ge6$. Then
$|E(G)|\le(3n-6)/2$. Equality is attained for every even $n\ge6$, and is attained
by a nonbipartite graph for every even $n\ge10$.
\end{theorem}

\begin{theorem}\label{thm:main-1}
Let $G$ be a minimal elementary graph different from $K_2$. Then
$\nu_2(G)\ge\Delta(G)$. Equality is attained for $n=4$ and for every even $n\ge8$.
\end{theorem}

\section{Preliminaries}\label{sec:pre}


In a matching covered graph $G$ other than an even cycle, a {\it single ear} is an odd-length path whose internal vertices have
degree two. A {\it double ear} is a pair of vertex-disjoint single ears.
For an ear $R$, let $G-R$ denote the graph obtained from $G$ by deleting all edges and internal vertices of $R$.
A single ear $R$ is removable if $G-R$ is matching covered. A double ear $R=\{R_1,R_2\}$ is removable if $G-R$ is matching covered and neither $R_1$ nor $R_2$ is removable.

\begin{theorem}\cite{1983}\label{K4}
Every nonbipartite matching covered graph contains an even subdivision of either $K_4$ or $\overline{C_6}$ as a conformal subgraph.
\end{theorem}

\begin{theorem}\cite{Lucchesi2024}\label{F}
Given a matching covered graph $G$ and a proper conformal
matching covered subgraph $H$ of $G$, there exists a removable (single or double)
ear $R$ of $G$ such that $H$ is a conformal subgraph of $G-R$.
\end{theorem}

\begin{corollary}\label{RE}
Let $G$ be a matching covered graph and let $F$ be a nonempty proper subset of $E(G)$. If $G-F$ is matching covered, then $F$ contains a removable edge or a removable doubleton of $G$.
\end{corollary}

\proof Note that
the graph $G-F$ is a proper conformal spanning subgraph of $G$.
Theorem~\ref{F} implies that there exists a removable (single or double)
ear $R$ of $G$ such that $G-F$ is a conformal subgraph of $G-R$. Since $G-F$ spans $G$ and is a subgraph of $G-R$, the ear $R$ has no internal vertices and $E(R)\subseteq F$. Thus $F$ contains a removable edge or a removable doubleton of $G$.
\endproof

\begin{theorem}\cite{Carvalho1999}\label{removable-ears}
Let $G$ be a matching covered graph of order at least four that is not an even cycle. Then $G$ has at least $\Delta(G)$ pairwise edge-disjoint removable ears.
\end{theorem}

\begin{theorem}\label{brace}\cite{ThinBraces}
Every edge of a brace of order at least six is removable.
\end{theorem}

\begin{theorem}\label{Solid}\cite{SolidReport}
Every vertex of a solid brick of order at least six is incident with at most two nonremovable edges.
\end{theorem}

Suppose that vertices $x_1,x_2$ in disjoint graphs $G_1,G_2$ have the same
degree. Fix a bijection between their incident edges. The {\it splice} of $G_1$ and
$G_2$ at $x_1,x_2$ is obtained by deleting $x_1,x_2$ and joining the remaining endpoints of each pair of corresponding edges. The original cut edges provide the bijection for
recovering a graph from its two contractions.

\begin{theorem}\cite{Lucchesi2018}\label{splicing}
Any splice of two matching covered graphs is also matching covered.
\end{theorem}


\section{Characterizations of minimal elementary graphs}\label{sec:mini}

An elementary graph $G$ remains elementary after the deletion of an edge $e$ if and only if $G$ has a matching covered spanning subgraph that avoids $e$. We use this observation to show that the minimal elementary graphs are precisely the minimal matching covered graphs with no removable doubletons. For graphs of order at least four other than even cycles, we give a second characterization in terms of even subdivisions of the removable edges and removable doubletons of a matching covered graph.

\begin{proposition}\label{main}
For a graph $G$ of order at least four, the following are equivalent.
\begin{enumerate}
\item $G$ is minimal elementary.
\item $G$ is matching covered and has no proper matching covered spanning subgraph.
\item $G$ is matching covered and there is no nonempty $F\subseteq E(G)$ such that $G-F$ is matching covered.
\item $G$ is matching covered and has neither removable edges nor removable doubletons.
\end{enumerate}
\end{proposition}

\proof
Let $G$ be a minimal elementary graph and let $T$ be a matching covered spanning subgraph of $G$. If $T\ne G$, choose $e\in E(G)\setminus E(T)$. Then $T$ is also a matching covered spanning subgraph of $G-e$, contrary to the minimality of $G$. Thus $T=G$, and (ii) follows. Clearly, (ii) implies (iii), and (iii) implies (iv).

Assume (iv). Suppose, to the contrary, that $G-e$ is elementary for some $e\in E(G)$. Then $G-e$ has a matching covered spanning subgraph $T$. Corollary~\ref{RE} implies that $E(G)\setminus E(T)$ contains a removable edge or a removable doubleton of $G$, a contradiction.\endproof


\begin{corollary}
A graph is a minimal elementary graph if and only if it is a minimal matching covered graph with no removable doubletons.
\end{corollary}

\textbf{Proof of Theorem \ref{thm:main-2}} Necessity. Let $\R$ denote the set of removable ears of $G$. By Proposition~\ref{main}(iv), $G$ has neither removable edges nor removable doubletons. Thus each ear in $\R$ has a constituent path of length at least three.  Reduce each constituent path of an ear in $\R$ to a single edge, leaving paths of length one unchanged, and denote the resulting graph by $H$. For each $R\in\R$, let $\overline R$ be the set of edges of $H$ corresponding to the constituent paths of $R$, and let $\R'=\{\overline R:R\in\R\}$.

We claim that $\R'$ is the set of all removable edges and removable doubletons of $H$. Suppose that $H$ has a removable edge or a removable doubleton $Q$ that does not belong to $\R'$. Since distinct removable edges and doubletons of $H$ are disjoint, no edge of $Q$ is obtained by reducing an odd-length path of length at least $3$ to a single edge. Hence $G-Q$ is an even subdivision of $H-Q$. If $H-Q\cong K_2$, then $Q$ must be a single edge and $H$ must consist of two parallel edges, in which case $G$ would be an even cycle. Thus $H-Q\not\cong K_2$, and its even subdivision $G-Q$ is matching covered. It follows that $Q$ is also a removable edge or a removable doubleton of $G$, contrary to Proposition~\ref{main}(iv). Thus, $G$ can be obtained from the matching covered graph $H$ by performing even subdivisions on all its removable edges and removable doubletons.

Sufficiency. Let $G$ be obtained from some matching covered graph $H$ by performing even subdivisions on all removable edges and removable doubletons of $H$. Then $G$ is matching covered and has neither removable edges nor removable doubletons. Proposition \ref{main} implies that $G$ is a minimal elementary graph.\endproof

\section{The edge bound}\label{sec:edge}

Let $\Q(G)$ consist of the  removable edges  and removable doubletons of $G$. Let $\rho(G)=|\Q(G)|$. For a minimal elementary graph, Proposition~\ref{main} gives $\rho(G)=0$.
We first give a lower bound on $\rho(G)$ for any matching covered graph $G$. The following lemma gives the estimate needed for induction. Note that the two edges of each removable doubleton are nonadjacent.

\begin{lemma}\label{cut}
Let $C$ be a nontrivial separating cut of a matching covered graph $G$, and let $G_1$ and $G_2$ be  the two $C$-contractions of $G$. For $i\in\{1,2\}$, let $A_i:=\{e\in C:e\in Q\text{ for some }Q\in\Q(G_i)\}$.
Then $$\rho(G)\ge \rho(G_1)+\rho(G_2)-|A_1\cup A_2|\ge \rho(G_1)+\rho(G_2)-|C|.$$

\end{lemma}

\proof Let $x_i$ denote the contraction vertex of $G_i$ for $i\in\{1,2\}$. We identify each edge of $C$ with its copies in the two contractions. Thus all edges of $C$ are incident with $x_i$ in $G_i$. In particular, $E(G_1)\cap E(G_2)=C$,
and the edges outside $C$ occur in exactly one of the two contractions.

Since the two edges of a removable doubleton cannot be adjacent, every member of $\Q(G_i)$ meets $C$ in at most one edge. Consequently, exactly $|A_i|$ members of $\Q(G_i)$ meet $C$, and hence
$$
\bigl|\{Q\in\Q(G_i):Q\cap A_i=\emptyset\}\bigr|
=
\rho(G_i)-|A_i|.
$$

\inclaim If $Q\in\Q(G_i)$ and $Q\cap A_i=\emptyset$, then $Q$ contains a removable edge or a removable doubleton of $G$.

Since $Q$ is removable in $G_i$, $G_i-Q$ is matching covered. $Q\cap A_i=\emptyset$ implies that $Q\cap \partial_{G_i}(x_i)=\emptyset$. It follows that $G-Q$ is  a splice of the matching covered graphs $G_i-Q$ and $G_{3-i}$. By Theorem~\ref{splicing}, $G-Q$ is matching covered. Hence $Q$ contains a removable edge or a removable doubleton of $G$ by Corollary~\ref{RE}.

\inclaim There exist pairwise disjoint sets $F_e\subseteq E(G)$, indexed by $e\in A_1\cap A_2$, each containing a removable edge or a removable doubleton of $G$.

For each $e\in A_1\cap A_2$ and $i\in\{1,2\}$, let $Q_e^i$ be the unique member of $\Q(G_i)$ containing $e$. Let $F_e=Q_e^1\cup Q_e^2$. Then $G_i-Q_e^i$ is matching covered. Since $Q_e^i\cap C=\{e\}$, the graph $G-F_e$ is a splice of the matching covered graphs $G_1-Q_e^1$ and $G_2-Q_e^2$. Hence $G-F_e$ is matching covered by Theorem~\ref{splicing}. By Corollary~\ref{RE}, $F_e$ contains a removable edge or a removable doubleton of $G$. For $e\neq f$, $Q_e^i\cap Q_f^i=\emptyset$. Since the two contractions share only the edges of $C$, we have $F_e\cap F_f=\emptyset$.

Claims 1 and 2 imply that $\rho(G)\ge \rho(G_1)-|A_1|+\rho(G_2)-|A_2|+|A_1\cap A_2|=\rho(G_1)+\rho(G_2)-|A_1\cup A_2|\ge \rho(G_1)+\rho(G_2)-|C|$.\endproof

Note that contracting a simple graph may still yield parallel edges. For this reason, our induction begins with the base case for multigraphs.

\begin{lemma}\label{four}
If $G$ is a matching covered multigraph of order four and $G\ncong C_4$, then
$\rho(G)\ge |E(G)|-3.$
For the simple four-cycle, $\rho(C_4)=0$.
\end{lemma}

\proof $C_4$ has neither removable edges nor removable doubletons, i.e., $\rho(C_4)=0$.

Since $G$ is connected and each allowed edge must have an opposite edge on the two remaining vertices, the underlying graph $G^*$ of $G$ is $C_4$ or $K_4$.

Suppose first that $G^*\cong C_4$. Since $G\ncong C_4$, at least one edge of $G$ has a parallel copy. Every edge with a parallel copy is removable. Thus at most three edges of $G$ are nonremovable. Hence $\rho(G)\ge |E(G)|-3.$

If $G^*\cong K_4$, consider a perfect matching $\{e,f\}$ of $G^*$  and let $a$ and $b$ be the multiplicities of $e$ and $f$ in $G$, respectively. For $a=b=1$, it is easy to see that $\{e,f\}$ is a removable doubleton of $G$. If $a+b\ge3$, at most one of the $a+b$ edges has no parallel edge. As every edge having a parallel edge is removable, at least $a+b-1$ of these edges are removable.

The three perfect matchings $M_1,M_2,M_3$ of $K_4$ partition its edge set. For each $i\in\{1,2,3\}$, let $a_i$ and $b_i$ be the multiplicities in $G$ of the two edges of $M_i$. Then $\rho(G)\ge\sum_{i=1}^{3}(a_i+b_i-1)=|E(G)|-3$.
\endproof

\begin{theorem}\label{bound}
Let $G$ be a matching covered multigraph of even order $n\ge4$ with $G\ncong C_4$. Then
$\rho(G)\ge |E(G)|-\frac{3n-6}{2}$.
\end{theorem}

\proof We use induction on $n$. The case $n=4$ is Lemma~\ref{four}; assume $n\ge6$.

Suppose first that $G$ has no nontrivial separating cut. Then $G$ has no nontrivial tight cut, and is either a brace or a solid brick. For a brace, Theorem \ref{brace} implies that every edge is removable and $\rho(G)=|E(G)|$. For a solid brick, let $H$ be the underlying simple graph of $G$. Then $H$ is also a solid brick. Let $e$ be a nonremovable edge of $G$. Since every edge with a parallel edge is removable, $e$ has no parallel edge in $G$. Let $e'$ be the edge of \(H\) corresponding to $e$. If $e'$ were removable in $H$, then $H-e'$ would be matching covered. Since $H-e'$ is the underlying simple graph of $G-e$, this would imply that $G-e$ is matching covered, a contradiction. Thus, every nonremovable edge of $G$ corresponds to a nonremovable edge of $H$. Theorem \ref{Solid} implies that each vertex of $H$ is incident with at most two nonremovable edges.
Let $N$ denote the number of nonremovable edges of $G$. Then $G$ has $|E(G)|-N$ removable edges. Counting incidences gives $2N\le 2n$, and hence $N\le n$. Hence,
$$\rho(G)\ge |E(G)|-N\ge |E(G)|-n\ge |E(G)|-\frac{3n-6}{2}$$
for $n\ge6$.

Now let $C$ be a nontrivial separating cut of $G$ with contractions $G_1,G_2$ of orders $n_1,n_2$. Both orders are even, smaller than $n$, and at least four. Obviously, $n_1+n_2-2=n$ and $|E(G)|=|E(G_1)|+|E(G_2)|-|C|$.

If neither $G_1$ nor $G_2$ is $C_4$, by the inductive hypothesis, $\rho(G_i)\ge |E(G_i)|-\frac{3n_i-6}{2}$ for $i\in\{1,2\}$.
Lemma \ref{cut} implies that $\rho(G)\ge \rho(G_1)+\rho(G_2)-|C|.$  It follows that $$ \rho(G)\ge |E(G_1)|-\frac{3n_1-6}{2}+|E(G_2)|-\frac{3n_2-6}{2}-|C|=|E(G)|-\frac{3n-6}{2}.$$

If both $G_1$ and $G_2$ are isomorphic to $C_4$, then we have  $|C|=2$ and the contraction vertex of $G_2$ has degree two. Deleting the contraction vertex from each $G_i$ leaves a path on three vertices. The two edges of $C$ join the ends of these paths, and therefore $G\cong C_6$. It follows that  $\rho(G)=0=|E(G)|-\frac{3n-6}{2}$.

If exactly one of $G_1$ and $G_2$ is isomorphic to $C_4$, we can assume that $G_1\cong C_4$ and $G_2\ncong C_4$. Then $|C|=2$ and the contraction vertex of $G_2$ has degree two. No edge of $C$ is removable in $G_2$ or belongs to a removable doubleton of $G_2$. Claim 1 in the proof of Lemma~\ref{cut} implies that $\rho(G)\ge\rho(G_2)$. By the inductive hypothesis, $\rho(G_2)\ge |E(G_2)|-\frac{3n_2-6}{2}$. It follows that $$\rho(G) \ge |E(G_2)|-\frac{3n_2-6}{2} \ge |E(G)|-2-\frac{3(n-2)-6}{2}\ge |E(G)|
-\frac{3n-6}{2}.$$
\endproof

By definition, a minimal matching covered graph has no removable edges. Theorem~\ref{bound} therefore gives the following corollary.

\begin{corollary}
Let $G$ be a minimal matching covered graph of order $n\ge6$, and let $\rho_2(G)$ be its number of removable doubletons. Then
$|E(G)|\le\frac{3n-6}{2}+\rho_2(G).$
\end{corollary}

\textbf{Proof of Theorem~\ref{thm:main}}
A minimal elementary graph $G$ is matching covered and has $\rho(G)=0$ by Proposition~\ref{main}. For $|V(G)|\ge6$, Theorem~\ref{bound} gives $|E(G)|\le(3|V(G)|-6)/2$. The matching covered simple graphs of order four are $C_4$ and $K_4$. The latter has a removable doubleton consisting of any two opposite edges, so only $C_4$ is minimal elementary.

For each even integer $n\ge 6$, we construct a minimal elementary graph $G_n$ with $n$ vertices and $(3n-6)/2$ edges.

Let $G_6=C_6$. Let $G_8$ consist of three internally vertex-disjoint paths of length three with the same two endpoints. It is easy to see that $G_6$ and $G_8$ are minimal elementary graphs.

\begin{figure}[htbp]
\centering
\begin{tikzpicture}[x=0.84cm,y=0.84cm,line cap=round,line join=round,
 dot/.style={circle,inner sep=0pt,minimum size=4pt,fill=black},
 mid/.style={line width=1.35pt},every node/.style={font=\small}]
\begin{scope}
\coordinate (u) at (0,0); \coordinate (v) at (3.55,0);
\foreach \y/\id in {0.86/a,0/b,-0.86/c}{
 \coordinate (p\id) at (1.12,\y); \coordinate (q\id) at (2.43,\y);
 \draw (u)--(p\id) (q\id)--(v); \draw[mid] (p\id)--(q\id);
 \node[dot] at (p\id) {}; \node[dot] at (q\id) {};
}
\node[dot,label=left:$u$] at (u) {}; \node[dot,label=right:$v$] at (v) {};
\node at (1.78,-1.50) {$G_8$};
\end{scope}
\begin{scope}[xshift=6.65cm]
\coordinate (h) at (0,-0.14); \coordinate (a) at (0,1.42);
\coordinate (b) at (-1.75,-1); \coordinate (c) at (1.75,-1);
\draw (a)--(b)--(c)--cycle;
\foreach \z in {a,b,c}{
 \path (h)--(\z) coordinate[pos=.35] (p) coordinate[pos=.69] (q);
 \draw (h)--(p) (q)--(\z); \draw[mid] (p)--(q);
 \node[dot] at (p) {}; \node[dot] at (q) {};
}
\node[dot,label=left:$v_1$] at (h) {}; \node[dot,label=above:$v_2$] at (a) {};
\node[dot,label=left:$v_3$] at (b) {}; \node[dot,label=right:$v_4$] at (c) {};
\node at (0,-1.50) {$G_{10}$};
\end{scope}
\end{tikzpicture}
\caption{Extremal graphs of orders eight and ten. The three pairwise vertex-disjoint $2$-lines in each
graph are drawn in bold.}\label{fig:small}
\end{figure}
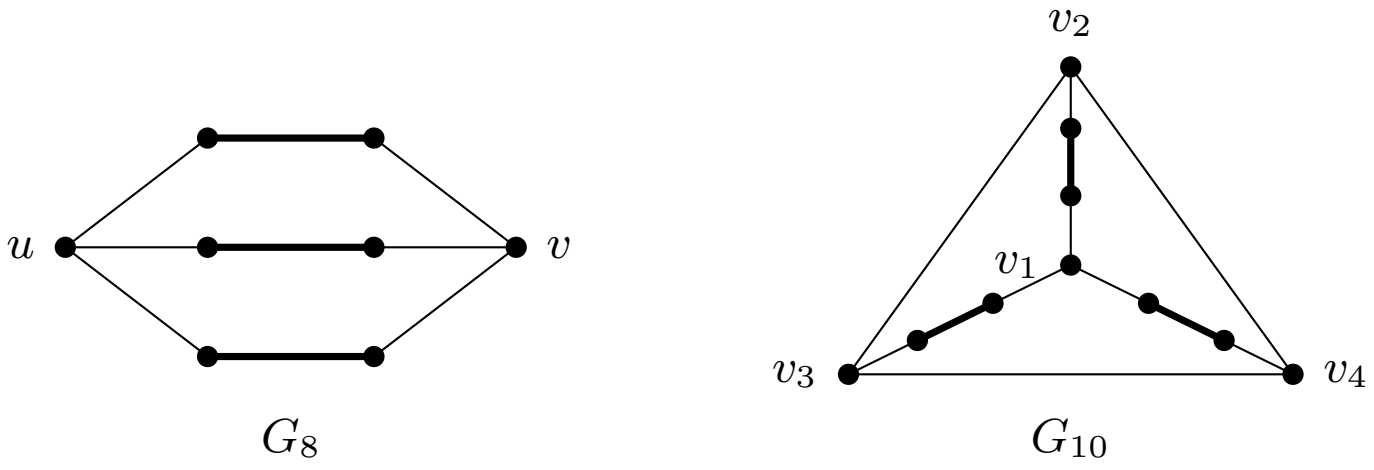

Now let $n\ge 10$. Start with a copy of $K_4$ on vertices $v_1,v_2,v_3,v_4$, and add $(n-10)/2$ edges, each parallel to an edge incident with $v_1$. Denote the resulting multigraph by $H_n$. Obviously,
$d_{H_n}(v_1)=\frac{n-4}{2}$.
Let $G_n$ be obtained from $H_n$ by replacing each edge incident with $v_1$ by a path of length three, where all new internal vertices are distinct. Figure~\ref{fig:small} shows $G_8$ and $G_{10}$.

The graph $H_n$ is matching covered because its underlying simple graph is $K_4$. As $G_n$ is an even subdivision of $H_n$, it is matching covered too. By construction, $|V(G_n)|=4+2d_{H_n}(v_1)=n$ and $|E(G_n)|=3+3d_{H_n}(v_1)=(3n-6)/2$.

 To show that $G_n$ is minimal elementary, let $T_n$ be a matching covered spanning subgraph of $G_n$. Since $\delta(T_n)\ge2$, $T_n$ contains both edges incident with each vertex of degree two in $G_n$. Thus $T_n$ contains every edge of every path replacing an edge incident with $v_1$. Let $v_iv_j$ be an edge of the triangle $G_n[\{v_2,v_3,v_4\}]$, and let $v_k$ be its remaining vertex. Choose a path $v_1p qv_k$ in $G_n$. Since $v_1p\in E(T_n)$, there is a perfect matching of $T_n$ containing $v_1p$. This matching also contains $qv_k$ and, on every other path replacing an edge incident with $v_1$, its middle edge. Consequently, it contains $v_iv_j$. Thus $T_n$ contains every edge of the triangle, and hence $T_n=G_n$. Therefore, $G_n$ has no proper matching covered spanning subgraph and is minimal elementary.\endproof

\section{Vertex-disjoint 2-lines}\label{sec:line}

\textbf{Proof of Theorem~\ref{thm:main-1}}
By Proposition~\ref{main}, $G$ is matching covered and has no proper matching covered spanning subgraph. If $G=C_{2k}$, then $k\ge2$ and $\Delta(G)=2$, and any perfect matching of the cycle provides $k\ge2$ pairwise vertex-disjoint 2-lines.

Suppose that $G$ is not an even cycle. By Theorem~\ref{removable-ears}, $G$ has at least $\Delta(G)$ pairwise edge-disjoint removable ears. Each such ear has a constituent path of length at least three and hence contains a $2$-line. Otherwise it is either a single edge or a double ear consisting of two single edges. Deleting it removes no vertex and leaves a proper matching covered spanning subgraph, contrary to Proposition~\ref{main}. Thus $G$ has at least $\Delta(G)$ pairwise vertex-disjoint 2-lines.

For $n=4$, $C_4$ is a minimal elementary graph and has two vertex-disjoint $2$-lines. For every even $n\ge8$, the graph $G_n$ constructed in the proof of Theorem~\ref{thm:main} also attains the lower bound on $\nu_2(G_n)$. In $G_8$, the three middle edges are precisely the $2$-lines. For $n\ge10$, let $v_1$ be the vertex specified in the construction of $G_n$. By construction, $v_1$ has maximum degree, and its neighbors and their neighbors other than $v_1$ are distinct vertices of degree two. The edges joining these vertices are the only $2$-lines of $G_n$. Thus, $G_n$ has exactly $\Delta(G_n)$ $2$-lines.
\endproof

\textbf{Remark 1:} Another family of examples can be obtained from odd wheels. Let $W$ be a wheel with hub $v$ and odd rim $C_{2k+1}$, where $k\ge1$. Let $G$ be obtained from $W$ by replacing each spoke with a path of length three. Since $W$ is matching covered, so is $G$.

To see that $G$ is minimal elementary, let $T$ be a matching covered spanning subgraph of $G$. Every internal vertex of a subdivided spoke has degree two in $G$; hence $T$ contains all edges of the subdivided spokes. Moreover, for each edge of the rim, there is a subdivided spoke such that every perfect matching containing its edge incident with $v$ also contains that rim edge. Therefore, $T$ contains every rim edge, and $T=G$. Thus $G$ is minimal elementary. The middle edges of the subdivided spokes are precisely the $2$-lines of $G$. They are pairwise vertex-disjoint, and their number is
$2k+1=\Delta(G)$.

The $2$-lines also restrict the possible orders. We first describe what
happens at small order and then obtain a bound for all nonbipartite graphs in the
class.

\begin{corollary}\label{eight}
Every minimal elementary graph on at most eight vertices is bipartite.
\end{corollary}

\proof Let $G$ be a minimal elementary graph with $n\le8$ vertices. Since $G$ is matching covered, $n$ is even. If $n=2$, then $G\cong K_2$. For $n\ge4$, $G$ is 2-connected. If $\Delta(G)=2$, then $G$ is an even cycle.

Suppose that $\Delta(G)\ge3$. Theorem \ref{thm:main-1} implies that $G$ has at least $\Delta(G)$ pairwise vertex-disjoint $2$-lines. Hence $G$ has at least $2\Delta(G)$ vertices of degree two and at least one vertex of larger degree. Thus
$n\ge 2\Delta(G)+1.$

Since $n\le8$ and $n$ is even, we have $n=8$ and $\Delta(G)=3$. It \engedit{follows} that $G$ has exactly two vertices of degree three, say $u$ and $v$, and six vertices of degree two. As $G$ is 2-connected, it consists of three internally vertex-disjoint $u$-$v$ paths. The three vertex-disjoint $2$-lines cover all six vertices of degree two. Consequently, each of the three paths has an even number of internal vertices and hence has odd length. Therefore, $G$ is bipartite.
\endproof

In particular, $\nu_2(C_6)=3>2=\Delta(C_6)$. This explains the exception at
order six in the sharpness statement of Theorem~\ref{thm:main-1}.

\begin{corollary}\label{order}
If $G$ is nonbipartite and minimal elementary, then
 $|V(G)|\ge 2\Delta(G)+4$.
Consequently, every such graph has at least ten vertices. The bound is sharp for every integer $\Delta\ge3$.
\end{corollary}

\proof
Theorem \ref{thm:main-1} implies that $G$ has at least $2\Delta(G)$ degree-two vertices. Theorem \ref{K4} implies that $G$ contains, as a conformal subgraph, an even subdivision of $K_4$ or of the triangular prism $\overline{C_6}$. Here every original edge is replaced by an odd-length path. The branch vertices of either subdivision yield at least four distinct vertices of degree at least three in $G$. Hence $|V(G)|\ge 2\Delta(G)+4$.

Corollary \ref{eight} implies that no such graph has fewer than ten vertices. For every integer $d\ge3$, the graph $G_{2d+4}$ constructed in the proof of Theorem~\ref{thm:main} has maximum degree $d$ and attains equality.
\endproof

\section*{Acknowledgement}

This work was supported by the National Natural Science Foundation of China (Grants 12101203 and 12271235), the Natural Science Foundation of Fujian Province (Grant No.~2026J002034), and the Fujian Key Laboratory of Granular Computing and Applications (Minnan Normal University).

\end{document}